\documentclass[12pt,reqno,oneside]{amsart}
\usepackage[T1]{fontenc}
\usepackage{amsmath,mathtools}
\usepackage{newtxtext,newtxmath}
\usepackage[a4paper,textwidth=156mm,textheight=229mm,headheight=15pt,headsep=7mm,footskip=11mm,centering]{geometry}
\usepackage{microtype}
\usepackage{xcolor}
\definecolor{link}{HTML}{164C65}
\usepackage[unicode,colorlinks,linkcolor=link,citecolor=link,urlcolor=link,bookmarksnumbered]{hyperref}
\hypersetup{pdftitle={The Macaev ideal and boundary spectra of compressed shifts},
pdfsubject={Spectra of quotient modules and inverse spectral problems for analytic Hilbert spaces},
pdfauthor={Guanzhi Qi and Wei He}}
\usepackage{fancyhdr}
\fancypagestyle{firstpage}{\fancyhf{}\fancyfoot[C]{\small\thepage}}
\allowdisplaybreaks[1]
\newtheorem{theorem}{Theorem}[section]
\newtheorem{proposition}[theorem]{Proposition}
\newtheorem{lemma}[theorem]{Lemma}
\newtheorem{corollary}[theorem]{Corollary}
\theoremstyle{remark}
\newtheorem{remark}[theorem]{Remark}
\newtheorem{example}[theorem]{Example}
\numberwithin{equation}{section}
\newcommand{\D}{\mathbb D}
\newcommand{\T}{\mathbb T}
\newcommand{\C}{\mathbb C}
\newcommand{\R}{\mathbb R}
\newcommand{\Hil}{\mathcal H}
\newcommand{\E}{\mathcal E}
\newcommand{\G}{\mathcal G}
\newcommand{\J}{\mathcal J}
\newcommand{\M}{\mathcal S_{\omega}}
\newcommand{\K}{\mathcal K}
\newcommand{\Q}{\mathcal Q}
\newcommand{\se}{\sigma_{\mathrm e}}
\newcommand{\diag}{\operatorname{diag}}
\newcommand{\tr}{\operatorname{tr}}
\newcommand{\ran}{\operatorname{ran}}
\newcommand{\dist}{\operatorname{dist}}
\newcommand{\Hol}{\operatorname{Hol}}
\newcommand{\up}{\operatorname{up}}
\newcommand{\chol}{\operatorname{chol}}
\newcommand{\eps}{\varepsilon}
\newcommand{\ueq}{\simeq}
\newcommand{\ii}{\mathrm i}
\title[The Macaev ideal and boundary spectra of compressed shifts]{The Macaev ideal and boundary spectra\\ of compressed shifts}
\author[G. Qi]{Guanzhi Qi}
\address{Guanzhi Qi: School of Mathematics, Southeast University,
  Nanjing, Jiangsu 211189, China.} \email{gzqi@seu.edu.cn}

\author[W. He]{Wei He}
\address{Wei He (corresponding author): School of Mathematics, Southeast University,
  Nanjing, Jiangsu 211189, China.} \email{hewei@seu.edu.cn}
\begin{document}
\begin{abstract}
Let $S_A$ be the compressed shift associated with a zero set $A$ in an analytic Hilbert space on the unit disc.
We prove that $\sigma(S_A)=\overline A$ whenever $D_M=I-M_zM_z^*$ belongs to the Macaev ideal, with no restriction on the norm of the coordinate multiplier $M_z$.
For contractive $M_z$, we classify the possible boundary spectra $\sigma(S_A)\cap\T$ for a prescribed unitary equivalence class of $D_M$ and a prescribed nonempty closed set $F$ of boundary accumulation points of the zeros.
Let $D$ be any positive compact contraction outside the Macaev ideal with $1$ as a simple eigenvalue.
With $D_M$ unitarily equivalent to $D$, a closed set $K\subseteq\T$ occurs as the boundary spectrum if and only if $F\subseteq K$ and every connected component of $K$ meets $F$.
In each realization $K$ is the essential spectrum of $S_A$.
In particular, simple positive real zeros tending to $1$ can give rise to the entire unit circle as essential spectrum.
The construction combines triangular matrices with prescribed singular values and a rank-one coupling to a weighted Hardy space.
\end{abstract}
\maketitle
\thispagestyle{firstpage}

\section{Introduction and main results}\label{sec:intro}

Can a sequence of positive real zeros tending to $1$ give rise to a compressed shift whose spectrum contains the entire unit circle?
In the Hardy and Bergman spaces the only spectral points on the circle are limits of zeros \cite{Moe,Hed}.
He and Zhu \cite[Theorem~3.1]{HZ} obtained the same conclusion for a class of analytic Hilbert spaces in which the coordinate multiplier $M_z$ is contractive and $I-M_zM_z^*$ belongs to a Schatten class.

We show that the answer depends on how rapidly the singular values of $I-M_zM_z^*$ decay.
Membership in the Macaev ideal forces the zeros to determine the spectrum, even when $M_z$ is noncontractive.
Outside this ideal the answer to the opening question is affirmative for every admissible compact defect.
More generally, we determine which parts of the circle can occur in the spectrum for a prescribed defect and a prescribed set of boundary accumulation points.

Let $\D$ denote the open unit disc and $\T=\partial\D$.
By an \emph{analytic Hilbert space} we mean a nonzero Hilbert space $\Hil\subset\Hol(\D)$ with bounded point evaluations that is invariant under multiplication by $z$ and satisfies the division property
\begin{equation}\label{eq:division}
 f\in\Hil,\quad f(\lambda)=0,\quad\lambda\in\D
 \quad\Longrightarrow\quad f/(z-\lambda)\in\Hil .
\end{equation}
These are hypotheses (1.1)--(1.4) of \cite{HZ}. The closed graph theorem gives $M=M_z\in\mathcal B(\Hil)$.
We call $D_M=I-MM^*$ the \emph{defect} of $M$.
For contractive $M$, this is the square of the usual defect operator of $M^*$.

Let $A$ be the full zero set of a nonzero function $f_0\in\Hil$, and let $m_a$ be the order of vanishing of $f_0$ at $a\in A$. Set
\[
 I_A=\{f\in\Hil:f^{(j)}(a)=0\text{ for }a\in A,\ 0\le j<m_a\},
 \qquad \Q_A=\Hil\ominus I_A .
\]
The compression $S_A=P_{\Q_A}M|_{\Q_A}$ is unitarily equivalent to multiplication by $z$ on $\Hil/I_A$.
In set operations and spectral formulas we identify $A$ with its support.
Write
\[
 F_A=\overline A\cap\T,\qquad K_A=\sigma(S_A)\cap\T
\]
for the boundary accumulation set of $A$ and the \emph{boundary spectrum} of $S_A$, respectively.
The closure is taken in $\C$, and $\se$ denotes the Fredholm essential spectrum.

Let $\K$ denote the compact operators and $s_j(X)$ the singular values of $X\in\K$ in nonincreasing order, counted with multiplicity. The Macaev ideal is
\begin{equation}\label{eq:macaev}
 \M=\left\{X\in\K:\ \|X\|_\omega=\sum_{j\ge1}\frac{s_j(X)}{j}<\infty\right\}.
\end{equation}
The weights $1/(2j-1)$ give the same ideal. Every Schatten class of finite order lies in $\M$.

The kernels at a countable dense subset of $\D$ span $\Hil$ densely, so $\Hil$ is separable.
It is infinite dimensional since the functions $z^nf$, $n\ge0$, are linearly independent for $f\ne0$.
By division, evaluation at zero is nonzero and its kernel is $\ran M$.
Hence $\dim\ker M^*=1$, so if $M$ is contractive and $D_M$ is compact, then $D_M$ is a positive compact contraction with $1$ as a simple eigenvalue.

\begin{theorem}[Prescribed defect and boundary spectrum]\label{thm:main}
Let $D$ be a positive compact contraction on a separable infinite-dimensional Hilbert space with $\dim\ker(I-D)=1$, and let $F$ and $K$ be nonempty closed subsets of $\T$. The following conditions are equivalent.
\begin{enumerate}
\item[\textup{(i)}] There exist an analytic Hilbert space $\Hil$ with contractive coordinate multiplier $M$ and an infinite zero set $A$ of $\Hil$ such that
\[
 D_M\ueq D,\qquad F_A=F,\qquad K_A=K .
\]
\item[\textup{(ii)}] $F\subseteq K$, every connected component of $K$ meets $F$, and $K=F$ if $D\in\M$.
\end{enumerate}
Here $\ueq$ denotes unitary equivalence. In every realization,
\begin{equation}\label{eq:spec}
 \sigma(S_A)=A\cup K,\qquad \se(S_A)=K .
\end{equation}
In \textup{(i)}, one may choose all zeros to be simple and nonzero, with pairwise distinct moduli and $a/|a|\in F$ for every $a\in A$.
\end{theorem}

The prescribed data are the unitary equivalence class of the ambient defect $D_M$ and the sets $F$ and $K$.
The construction produces both $\Hil$ and the interior zeros $A$.
This distinction matters because, for a contractive multiplier, the Blaschke condition on $A$ already forces $K_A=F_A$ (Remark~\ref{rem:blaschke}).

When $F=\{1\}$ and $D\notin\M$, the possibilities for $K$ are $\{1\}$, the proper nondegenerate closed arcs containing $1$, and $\T$.
Taking $K=\T$ answers the opening question with all singular values and the nullity of the defect prescribed.

\begin{corollary}\label{cor:real}
Suppose $1>d_1\ge d_2\ge\cdots>0$, $d_j\to0$, and $\sum_j d_j/j=\infty$.
For each $q\in\{0,1,2,\ldots,\infty\}$ there exist an analytic Hilbert space with contractive coordinate multiplier $M$ and an infinite set $A\subset(0,1)$ of simple zeros such that
\begin{align*}
 s_1(D_M)&=1, & s_{j+1}(D_M)&=d_j\quad(j\ge1), & \dim\ker D_M&=q,\\
 \overline A&=A\cup\{1\}, & \sigma(S_A)&=A\cup\T, & \se(S_A)&=\T .
\end{align*}
\end{corollary}

\begin{proof}
Apply Theorem~\ref{thm:main} with $D=1\oplus\diag(d_j)\oplus 0_q$, $F=\{1\}$, and $K=\T$, where $0_q$ denotes the zero operator on a space of dimension $q$.
\end{proof}

The spectral formula in the Macaev case holds without contractivity. Together with Corollary~\ref{cor:real}, it characterizes $\M$ among two-sided ideals of compact operators.

\begin{theorem}\label{thm:ideal}
If $D_M\in\M$, then $\sigma(S_A)=\overline A$ for every zero set $A$ of $\Hil$, regardless of $\|M\|$.
Moreover, let $\J$ be a two-sided ideal of $\mathcal B(\ell^2)$ contained in $\K(\ell^2)$. The following conditions are equivalent.
\begin{enumerate}
\item[\textup{(i)}] For every analytic Hilbert space with contractive coordinate multiplier $M$ and $D_M\in\J$, one has $\sigma(S_A)=\overline A$ for every zero set $A$.
\item[\textup{(ii)}] $\J\subseteq\M$.
\end{enumerate}
The equivalence remains valid if the contractivity assumption in \textup{(i)} is dropped.
\end{theorem}

\subsection*{Relation to earlier work}
The connection between triangular truncation and the Macaev ideal goes back to Macaev \cite{Mac} and Gohberg and Kre\u{\i}n \cite{GK}.
Radjabalipour and Radjavi \cite[Corollary~2 and Example~2]{RR} proved a decomposability theorem for Schatten perturbations and constructed a direct sum of quasinilpotent operators with compact imaginary part and spectrum $[0,1]$.
In the Schatten case, the spectral formula without contractivity already follows by applying \cite[Lemmas~3(b) and~6]{RR} to the complete family of kernel chains in \eqref{eq:chains}.
Pokrzywa \cite[Theorem~3]{Pok} proved that a compact self-adjoint operator $Y$ belongs to $\M$ if and only if $X+\ii Y$ is decomposable for every bounded self-adjoint $X$.
His counterexample uses a partition of the eigenvalues into subsequences with controlled harmonic sums.
His spectral approximation theorem also yields the sufficiency assertion of Theorem~\ref{thm:ideal} (Remark~\ref{rem:pok}).

The component condition in Theorem~\ref{thm:main} is classical for triangular operators \cite[Proposition~4(ii)]{Her}.
For abstract triangular operators, Herrero \cite[Corollary~7]{Her} even allows one to prescribe a sequence $\Gamma$ of distinct points of $\D$ whose set of accumulation points is $F$.

To see this, suppose $F\subseteq K$ and every component of $K$ meets $F$.
Let $R=\diag(\Gamma)\oplus U$, where $U$ is a diagonal unitary with $\sigma(U)=\se(U)=K$.
Then $R$ is biquasitriangular and $\sigma(R)=\Gamma\cup K$.
Its isolated eigenvalues of finite multiplicity are precisely the points of $\Gamma$, all simple, and $\sigma(R)\setminus K$ has empty interior.
This verifies conditions (i) and (iii) of Herrero's corollary.

For condition (ii), a clopen subset of $\sigma(R)$ disjoint from $K$ is finite.
A clopen subset meeting $K$ contains an entire component of $K$, hence a point of $F$ and infinitely many terms of $\Gamma$.
In either case the number of terms equals the dimension of the corresponding spectral subspace.
The same argument gives (iv) for open sets meeting $K$ whose boundary misses $K$.
The resulting bitriangular compact perturbation of $R$ has diagonal $\Gamma$ and essential spectrum $K$.
This construction leaves contractivity and the eigenvalues of the defect uncontrolled.

Two related realization theorems concern contractions.
K\'erchy \cite[Theorem~3]{Ker} realized every nonempty compact subset of the closed disc as the spectrum of a cyclic contraction of class $C_{00}$, meaning that the powers of both the contraction and its adjoint tend strongly to zero.
In his construction a separate model associated with a singular inner function accounts for the boundary spectrum.
The adjoint of this summand has no eigenvectors with eigenvalues in $\D$.
For a zero-set quotient, the generalized eigenvectors of $S_A^*$ associated with points of $\D$ must span $\Q_A$ densely.
For contractions quasisimilar to absolutely continuous unitaries, Gamal\textquoteright{} \cite[Theorem~4.4]{Gam} realized prescribed spectra on the circle with compact defect under a related condition on relatively clopen sets.
The distinguished subset of the circle in that setting is a regular spectral support.

Kre\u{\i}n \cite[p.~193]{Kre} describes a construction, attributed to Macaev and de Branges, in which $I-R^*R$ is prescribed outside $\M$ subject to restrictions on its nullity.
The invertible operator $R$ has spectrum $\T$ even on every nonzero subspace invariant under both $R$ and $R^{-1}$.
In particular, $R$ has no eigenvalues in $\D$.
In Theorem~\ref{thm:main}, we prescribe $D_M$ on the ambient space, with arbitrary nullity, and realize $K$ on a quotient generated by the kernel chains of $S_A^*$.

Davidson and Huang \cite[Theorem~3.2 and Corollary~3.3]{DH} characterized special universal triangular factorization by the Macaev condition.
Their Example~4.2 illustrates a phenomenon central to our construction.
Triangular matrices with constant diagonal can approach unitary matrices in norm while remaining a fixed distance from the identity.

\subsection*{Outline of the proof}
One difficulty is to preserve the eigenvalues of the defect.
For instance, if $C=X+\ii Y$ with $X=X^*$ and $Y\ge0$, the Cayley transform $T=(\ii I-C)(\ii I+C)^{-1}$ satisfies
\[
 I-T^*T=4(\ii I+C)^{-*}Y(\ii I+C)^{-1}.
\]
where $Q^{-*}=(Q^{-1})^*$.
This congruence generally changes the eigenvalues of $Y$.
We instead factor positive matrices whose eigenvalues we can specify directly.

The diagonals of the triangular blocks determine the interior zeros, while nearby unitaries determine the essential spectrum of the direct sum.
To obtain the prescribed arcs on the circle, we estimate all the phases of these unitaries and place one phase near a chosen endpoint of each arc.

Realizing the direct sum as a compression introduces a rank-one correction to the defect.
We cancel this correction by adding a rank-one operator before the factorization.

Section~\ref{sec:necessary} proves the spectral restrictions.
Section~\ref{sec:model} gives the analytic model, and Sections~\ref{sec:fourier} and~\ref{sec:selection} construct the finite blocks and their direct sum.
Section~\ref{sec:assembly} completes the proofs of the main results.
Section~\ref{sec:pick} applies the spectral formula to multiplier ideals on complete Pick spaces.

\section{Spectral restrictions}\label{sec:necessary}

We begin with the consequences of compactness alone. Throughout this section $M$ need only be bounded unless contractivity is explicitly assumed. Inner products are linear in the first variable.

\begin{proposition}\label{prop:necessary}
Suppose $D_M$ is compact. For every infinite zero set $A$,
\[
 \sigma(S_A)=A\cup K_A,\qquad \se(S_A)=K_A .
\]
Each $a\in A$ is an isolated eigenvalue of algebraic multiplicity $m_a$, and every connected component of $K_A$ meets $F_A$. If $M$ is contractive, every point of $K_A$ belongs to the continuous spectrum of $S_A$.
\end{proposition}

\begin{proof}
For $\lambda\in\C\setminus A$, multiplication by $z-\lambda$ preserves the order of vanishing at every $a\in A$ and hence is injective on $\Hil/I_A$.
For $\lambda\in\D\setminus A$, division gives the inverse
\[
 [f]\longmapsto\left[\frac{f-f(\lambda)f_0/f_0(\lambda)}{z-\lambda}\right].
\]

Let $R=S_A^*=M^*|_{\Q_A}$, and denote by $k_{a,j}$ the vector representing $f\mapsto f^{(j)}(a)$.
These functionals are bounded by the uniform boundedness principle on compact subsets of $\D$ and Cauchy's formula.
As in \cite[Proposition~2.4]{HZ},
\begin{equation}\label{eq:chains}
 \Q_A=\bigvee_{a\in A,\ 0\le j<m_a} k_{a,j},\qquad
 (R-\bar a I)k_{a,j}=j k_{a,j-1},\quad k_{a,-1}=0 .
\end{equation}
The first identity follows by taking orthogonal complements, and the second by differentiation.
Repeated division at $a$ gives a function in $\Hil$ that is nonzero at $a$.
Thus $k_{a,0}\ne0$, and the chain at $\bar a$ has length $m_a$.
It follows that $\sigma(S_A)\cap\D=A$.
The Riesz projection of $R$ at $\bar a$ fixes this chain and annihilates all the others.
By density, its range is exactly the span of the chain, which proves the multiplicity assertion.

The $M^*$-invariance of $\Q_A$ gives
\begin{equation}\label{eq:defcomp}
 I-R^*R=P_{\Q_A}D_M|_{\Q_A}.
\end{equation}
Thus the image of $R$ in the Calkin algebra is an isometry.
If $0\notin A$, then $R$ is invertible.
If $0\in A$, the Riesz projection at zero has finite rank and $R$ is invertible on the kernel of this projection.
In either case $R$ is Fredholm, so its image in the Calkin algebra is unitary.

It follows that $S_A-\lambda I$ is Fredholm for $|\lambda|>1$.
Its index is zero throughout this connected region, since the operator is invertible for large $|\lambda|$.
Injectivity now gives invertibility on the entire exterior.
At any point of $\T$ where $S_A-\lambda I$ is Fredholm, local constancy of the index again gives index zero and hence invertibility.
Together with the finite multiplicities in $\D$, this proves both spectral identities.

Suppose now that $M$ is contractive.
For $\lambda\in\T$, equality in the contraction inequality implies that any eigenvector of $S_A^*$ for $\bar\lambda$ is an eigenvector of $S_A$ for $\lambda$.
Injectivity of $S_A-\lambda I$ rules this out.
Its range is therefore dense, proving the assertion about the continuous spectrum.

Finally, $F_A\subseteq K_A$ by closedness of the spectrum.
Suppose a component of $K_A$ misses $F_A$.
Since $F_A$ is nonempty, $K_A\ne\T$.
Cut the circle at a point outside $K_A$ and identify $K_A$ with a compact subset of an open interval.
The component is a closed interval, possibly a singleton.
Points of the complement approach each endpoint from outside the component.
As the component has positive distance from $F_A$, two such points enclose a nonempty relatively clopen subset $C$ of $K_A$ disjoint from $F_A$.
Then $C$ is disjoint from the compact set $\overline A$, so it is clopen in $\sigma(S_A)$.
The Riesz projection of $R$ associated with $\{\bar z:z\in C\}$ must be nonzero, yet it annihilates every chain in \eqref{eq:chains}.
This contradiction proves the component condition by the argument of \cite[Proposition~4(ii)]{Her}.
\end{proof}

For finite $A$, the chains in \eqref{eq:chains} give $\sigma(S_A)=A$ directly.
We take the spectrum of the operator on the zero space to be empty.

\subsection{Triangular truncation}
Relative to an ordered orthonormal basis, let $\up X$ denote the strictly upper triangular part of $X$, and let $P(X)$ be its strictly lower triangular part plus half its diagonal.
We include a proof of the classical estimate below (see \cite[Proposition~5.4]{Kal}) to emphasize that the constant is independent of the matrix size.

\begin{lemma}\label{lem:tri}
There is an absolute constant $C$ such that, for every $X\in\M$,
\[
 \|\up X\|+\|P(X)\|\le C\|X\|_\omega .
\]
Both $\up X$ and $P(X)$ are compact.
\end{lemma}

\begin{proof}
First work in finite dimensions.
For unit vectors $x,y$, set $L=\up(yx^*)$ and assign mass $|x_j|^2+|y_j|^2$ to coordinate $j$.
Fix an integer $k\ge1$.
Partition the coordinates consecutively, isolating each coordinate of mass greater than $1/k$ and otherwise taking the longest available interval of mass at most $1/k$.
Each pair of adjacent intervals has combined mass greater than $1/k$.
Since the total mass is two, there are at most $4k+1$ intervals.

Deleting the diagonal blocks of $L$ leaves a matrix of rank at most $4k+1$, because the range of each block row lies in the span of the corresponding restriction of $y$.
Each deleted block has norm at most $1/(2k)$.
Indeed, singleton blocks vanish, and on any other interval $J$ the Hilbert--Schmidt norm is at most $\|x_J\|\|y_J\|\le1/(2k)$.
Thus $s_{4k+2}(L)\le1/(2k)$.
Together with $\|L\|\le1$, this gives $s_j(L)\le C_0/j$ for an absolute constant $C_0$.

Applying the trace inequality to $L$ and $X$ gives
\[
 |y^*(\up X)x|=|\tr(L^*X)|\le\sum_j s_j(L)s_j(X)\le C_0\|X\|_\omega .
\]
Taking adjoints and adding half the diagonal gives the estimate for $P$.
Passing to finite initial sections proves the same bound in infinite dimensions.
If $X_m$ is the sum of the first $m$ terms of a singular value expansion of $X$, then
\[
 \|X-X_m\|_\omega=\sum_{j\ge1}\frac{s_{m+j}(X)}{j}\longrightarrow0
\]
by dominated convergence.
The triangular parts of $X_m$ are Hilbert--Schmidt, so their operator norm limits are compact.
\end{proof}

\begin{proof}[Proof of the sufficiency assertion in Theorem~\ref{thm:ideal}]
Suppose $D_M\in\M$. We may assume $A$ is infinite.
As in Proposition~\ref{prop:necessary}, write $R=S_A^*$.
First suppose $0\notin A$.
List the chains in \eqref{eq:chains} one at a time, in order of increasing derivative within each chain.
Gram--Schmidt gives an upper triangular matrix for $R$ with diagonal entries $\bar a$, each repeated $m_a$ times.
Division at zero shows that $R$ is invertible.
Since each finite initial subspace is invariant under $R$ and the restriction is injective, $R$ maps that subspace onto itself.
Hence $R^{-1}$ is also upper triangular.
By \eqref{eq:defcomp},
\[
 X=R-R^{-*}=R^{-*}(R^*R-I)\in\M .
\]
Since $R^{-*}$ is lower triangular, $\up R=\up X$ is compact by Lemma~\ref{lem:tri}.
Consequently $R$ is a compact perturbation of its diagonal, whose essential spectrum is $\{\bar z:z\in F_A\}$.
Proposition~\ref{prop:necessary} gives $K_A=F_A$ and hence $\sigma(S_A)=\overline A$.

If $0\in A$, apply the preceding argument to the zero set of $f_0/z^{m_0}$.
The corresponding kernel chains span an $R$-invariant subspace of finite codimension in $\Q_A$.
The induced operator on the finite-dimensional quotient is nilpotent, so adjoining the chain at zero leaves the essential spectrum unchanged.
The conclusion again follows from Proposition~\ref{prop:necessary}.
\end{proof}

\begin{remark}\label{rem:pok}
Pokrzywa's approximation theorem \cite[Theorem~1(iii)]{Pok} gives another proof.
With $0\notin A$ and $R,X$ as above, take $\zeta\in\sigma(R)\cap\T$ and set $B=\bar\zeta R+\zeta R^{-1}$.
Then $2\in\sigma(B)$ by spectral mapping and $B-B^*=\bar\zeta X-\zeta X^*\in\M$.
For the finite initial compressions $B_n$ of $B$, Pokrzywa's theorem gives $\dist(2,\sigma(B_n))\to0$.
Each $B_n$ is upper triangular with diagonal entries of the form $\bar\zeta w+\zeta/w$, where $w=\bar a$.
The equation $\bar\zeta w+\zeta/w=2$ has the unique solution $w=\zeta$.
Since the closure of the diagonal entries of $R$ is compact and avoids zero, it contains $\zeta$.
Thus $\bar\zeta\in F_A$.
\end{remark}

\begin{remark}[A restriction on the interior zeros]\label{rem:blaschke}
Suppose $M$ is contractive and $A$ satisfies the Blaschke condition $\sum_{a\in A}m_a(1-|a|)<\infty$.
Then $\sigma(S_A)=\overline A$ without any compactness assumption.

Indeed, every $g\in H^\infty$ acts as a multiplier.
By dilating $g$ and taking Taylor polynomials, we can approximate $g$ locally uniformly by polynomials bounded by $\|g\|_\infty+1$ on $\D$.
Von Neumann's inequality gives a uniform bound on the corresponding operators, and point evaluations identify any weak operator cluster point with multiplication by $g$.

Let $B_A$ be the Blaschke product with zeros $A$, counted with multiplicity.
At each $\lambda\in\T\setminus F_A$, the function $B_A$ extends analytically across $\lambda$ and satisfies $|B_A(\lambda)|=1$.
Hence
\[
 g(z)=\frac{1-B_A(z)/B_A(\lambda)}{z-\lambda}\in H^\infty .
\]
Since $B_A\Hil\subseteq I_A$, multiplication by $g$ induces the inverse of $S_A-\lambda I$.
Contractivity excludes spectral points outside the closed disc, and the argument inside the disc in Proposition~\ref{prop:necessary} uses only division.
Thus $K_A$ can strictly contain $F_A$ only if the zeros fail the Blaschke condition.
\end{remark}

\section{Realizing a direct sum as a zero-set quotient}\label{sec:model}

For the converse in Theorem~\ref{thm:main}, we first construct an analytic model for a direct sum $T$ that represents $S_A$ itself.
An auxiliary weighted shift allows us to prescribe both the nullity and the positive eigenvalues of $D_M$.

\subsection{An auxiliary weighted shift}
Let $\rho=(\rho_j)_{j\ge0}$ be a null sequence in $[0,1)$. Set
\[
 w_j=(1-\rho_j)^{1/2},\qquad p_0=1,\qquad p_{j+1}=w_jp_j .
\]
Let $\G_\rho$ consist of the holomorphic functions $h(z)=\sum_{j\ge0} h_jz^j$ on $\D$ with finite norm
\[
 \|h\|_{\G_\rho}^2=\sum_{j\ge0}|h_j|^2p_j^2 .
\]
Since $p_j^{1/j}\to1$, the Cauchy--Schwarz inequality gives bounded point evaluations in $\D$.
In the orthonormal basis $(z^j/p_j)_{j\ge0}$, multiplication by $z$ is the weighted shift $W_\rho$ with weights $w_j$.
As $w_j\to1$, this shift is a compact perturbation of the unilateral shift.
For $\lambda\in\D$, the operator $W_\rho-\lambda I$ is therefore Fredholm of index $-1$.
It is injective, so its range has codimension one and must equal the kernel of evaluation at $\lambda$.
This proves \eqref{eq:division}.
Since $p_j\le1$, we have $H^2\subseteq\G_\rho$. Also,
\begin{equation}\label{eq:weighted}
 I-W_\rho^*W_\rho\ueq\diag(\rho_j),\qquad I-W_\rho W_\rho^*\ueq 1\oplus\diag(\rho_j).
\end{equation}

\begin{proposition}\label{prop:small}
The realization in Theorem~\ref{thm:main} exists whenever $D\in\M$ and $K=F$.
\end{proposition}
\begin{proof}
Write $D\ueq1\oplus\diag(\rho_j)$ in an eigenbasis that includes a basis of $\ker D$.
Choose $(\eta_n)$ in $F$ with every tail dense in $F$, and put $a_n=(1-2^{-n})\eta_n$, $n\ge1$.
The Blaschke product with simple zeros $a_n$ belongs to $H^2\subseteq\G_\rho$.
Now \eqref{eq:weighted} gives $D_M\ueq D$, and Section~\ref{sec:necessary} gives $K_A=F_A=F$.
\end{proof}

\subsection{The analytic model}
For the classical representation of operators by holomorphic eigenvector fields, see \cite[Theorem~8]{Zhu}.
Here we need to identify the subspace of functions vanishing on $A$ and to compute exactly how the coupling to $W_\rho$ changes the defect.

\begin{lemma}\label{lem:model}
Let $T=\bigoplus_{n\ge1}T_n$ on $\E=\bigoplus_{n\ge1}\C^{N_n}$, where each $T_n$ is an invertible strict contraction with simple eigenvalues and the block spectra are pairwise disjoint.
Suppose $B=I-T^*T$ is compact, and let $A=\bigcup_n\sigma(T_n)$.
Let $c\in\E$ satisfy
\begin{equation}\label{eq:c}
 cc^*\le B,\qquad c^*v\ne0\quad\text{for every nonzero eigenvector $v$ of a block.}
\end{equation}
For every sequence $\rho$ as above, there is an analytic Hilbert space $\Hil$ with contractive coordinate multiplier $M$ such that $A$ is the full zero set of a function in $\Hil$, all its zeros are simple, and
\begin{equation}\label{eq:realization}
 S_A\ueq T,\qquad
 D_M\ueq 1\oplus(B-cc^*)\oplus\diag(\rho_j).
\end{equation}
\end{lemma}

\begin{proof}
Write $B_n=I-T_n^*T_n$.
Since $B$ is compact, $\|B_n\|\to0$ and the least singular value of $T_n$ tends to $1$.
In particular, $A$ is discrete in $\D$.
For $|\lambda|\le r<1$ and all sufficiently large $n$,
\[
 \|(T_n-\lambda I)x\|\ge\big(\sqrt{1-\|B_n\|}-r\big)\|x\|\ge(1-r)\|x\|/2 .
\]
Thus the inverses on the tail are uniformly bounded on each such disc.
It follows that $\sigma(T)\cap\D=A$ and that $(zI-T)^{-1}$ has a simple pole at each $a\in A$, with residue equal to the rank-one Riesz projection $P_a$.

By the Weierstrass theorem, choose a holomorphic function $f$ on $\D$ with simple zeros precisely at the points of $A$.
For $x\in\E$ and $h\in\G_\rho$, define
\begin{equation}\label{eq:j}
 J(x,h)(z)=f(z)\big(h(z)+c^*(zI-T)^{-1}x\big),\qquad z\in\D\setminus A .
\end{equation}
The poles of the resolvent are canceled by the zeros of $f$, and the resulting holomorphic function satisfies
\begin{equation}\label{eq:eval}
 J(x,h)(a)=f'(a)c^*P_ax .
\end{equation}
If $J(x,h)$ vanishes on $A$, then \eqref{eq:c} gives $P_ax=0$ for every $a\in A$.
The spectral projections within each block sum to the identity, so $x=0$.
If $J(x,h)$ vanishes identically, \eqref{eq:j} now gives $h=0$.
Thus $J$ is injective.

Equip $\Hil=\ran J$ with the norm that makes $J$ unitary.
Equations~\eqref{eq:j} and~\eqref{eq:eval} give bounded point evaluations.
Since $f=J(0,1)$, the preceding argument identifies the vanishing subspace and its orthogonal complement as
\[
 I_A=J(0\oplus\G_\rho),\qquad \Q_A=J(\E\oplus0).
\]
Using $z(zI-T)^{-1}=I+(zI-T)^{-1}T$ in \eqref{eq:j}, we obtain
\begin{equation}\label{eq:L}
 MJ=JL,\qquad L(x,h)=(Tx,W_\rho h+c^*x),
\end{equation}
where $c^*x$ stands for the corresponding constant function.
In particular, $\Hil$ is invariant under multiplication by $z$ and $S_A\ueq T$.
Since the constant function $1$ has norm one and is orthogonal to $z\G_\rho$,
\begin{equation}\label{eq:leftdef}
 I-L^*L=(B-cc^*)\oplus(I-W_\rho^*W_\rho)\ge0 .
\end{equation}

This proves contractivity. To verify division, suppose $\lambda\in\D$ and $J(x,h)(\lambda)=0$.
We first find $y\in\E$ satisfying
\[
 (T-\lambda I)y=x,\qquad c^*y=h(\lambda).
\]
For $\lambda\notin A$, take $y=(T-\lambda I)^{-1}x$ and use \eqref{eq:j}.
For $\lambda=a\in A$, equation~\eqref{eq:eval} and condition~\eqref{eq:c} imply $P_ax=0$.
The restriction of $T-aI$ to $\ker P_a$ is invertible by the Riesz decomposition.
We can therefore solve the first equation in $\ker P_a$ and then add a suitable eigenvector for $a$ to satisfy the second equation, using \eqref{eq:c}.
Now $g=(h-c^*y)/(z-\lambda)$ belongs to $\G_\rho$ by division in that space.
Equation~\eqref{eq:L} gives $(M-\lambda I)J(y,g)=J(x,h)$, as required.

Finally, $L$ is injective and its range is closed of codimension one, by division at zero and \eqref{eq:L}.
In the polar decomposition $L=V|L|$, the isometry $V$ maps $\E\oplus\G_\rho$ unitarily onto $\ran L$ and intertwines $I-L^*L$ with the restriction of $I-LL^*$ to $\ran L$.
On $\ker L^*$, the operator $I-LL^*$ is the identity.
Combining \eqref{eq:weighted} and \eqref{eq:leftdef} proves \eqref{eq:realization}.
\end{proof}

\section{Triangular factors and prescribed arcs}\label{sec:fourier}

We seek finite triangular matrices whose eigenvalues approach $1$ while the spectrum of their direct sum contains a prescribed arc.
The key is to approximate each matrix in norm by a unitary whose eigenvalues we can locate on the circle.

For a positive definite matrix $A$, let $\chol(A)$ denote the lower triangular matrix with positive diagonal satisfying $\chol(A)\chol(A)^*=A$.
The following estimate compares a Cholesky factor with a unitary exponential.
The constant is independent of the matrix size.

\begin{lemma}\label{lem:chol}
Let $0\le B\le rI$ with $r<1$ and $\|B\|_\omega\le M_0$. If $K_0$ is skew-adjoint and commutes with $B$, then
\[
 \big\|\chol(I-B)-\exp(-K_0)\big\|
 \le C(r,M_0)\,\|P(B)-K_0\| .
\]
\end{lemma}
\begin{proof}
For $0\le s\le1$, put $L_s=\chol(I-sB)$ and $Y_s=\exp(-sK_0)$.
The Cholesky recursion is real analytic on the positive definite cone.
We use the differential of the Cholesky factorization (see \cite[Section~3]{Mur} for real matrices).
Differentiating $L_sL_s^*=I-sB$ and multiplying on the left by $L_s^{-1}$ and on the right by $L_s^{-*}$ gives
\[
 L_s^{-1}L_s'+(L_s^{-1}L_s')^*=-C_s,\qquad C_s=L_s^{-1}B L_s^{-*}.
\]
The matrix $L_s^{-1}L_s'$ is lower triangular with real diagonal, so this identity determines it uniquely.
In the notation of Lemma~\ref{lem:tri}, $L_s'=-L_sP(C_s)$.

Put $a=(1-r)^{-1/2}$ and $h(s)=\|L_s-Y_s\|$.
Then $\|L_s\|\le1$, $\|L_s^{-1}\|\le a$, and $\|L_s^{-1}-Y_s^*\|\le a h(s)$.
Since $Y_s^*BY_s=B$, we obtain
\begin{align*}
 C_s-B&=(L_s^{-1}-Y_s^*)B L_s^{-*}+Y_s^*B(L_s^{-*}-Y_s),\\
 \|C_s-B\|_\omega&\le a(a+1)M_0 h(s).
\end{align*}
Here the triangle inequality for $\|\cdot\|_\omega$ follows from the Ky Fan inequalities by summation by parts.
To compare the two paths, differentiate their product to obtain
\[
 (L_sY_s^*)'=-L_s(P(C_s)-K_0)Y_s^* .
\]
Since $h(s)=\|L_sY_s^*-I\|$ and $L_0=Y_0=I$, integration and Lemma~\ref{lem:tri} yield
\[
 h(s)\le s\|P(B)-K_0\|+C a(a+1)M_0\int_0^s h(t)\,dt .
\]
Gronwall's inequality gives the assertion with $C(r,M_0)=\exp(Ca(a+1)M_0)$.
In particular, the bound is independent of both the dimension and $\|K_0\|$.
\end{proof}

We next choose $K_0$ by expressing $P(B)$ in a Fourier basis.
The imaginary parts of the diagonal entries give the phases of the comparison unitary, while the off-diagonal entries form a commutator of small norm.
This connection between Fourier multipliers and triangular truncation also appears in \cite[Lemma~3.1]{DH} and \cite{STZ}.
For a related finite Fourier calculation involving cotangent eigenvalues, see \cite[Lemmas~4--5]{Zho}.

\begin{lemma}\label{lem:fourier}
Index the rows and columns from $0$ to $N-1$.
Let $q_j=\exp(2\pi\ii j/N)$ and $W=(q_j^r/\sqrt N)_{r,j}$.
For a real diagonal matrix $b=\diag(b_0,\ldots,b_{N-1})$, set $B=WbW^*$ and define
\begin{equation}\label{eq:kappa}
 \kappa_j=\frac{1}{2N}\sum_{p\ne j} b_p\cot\frac{\pi(p-j)}{N},
 \qquad K_0=W\diag(\ii\kappa_j)W^* .
\end{equation}
Then $K_0$ is skew-adjoint, commutes with $B$, and
\begin{equation}\label{eq:commutator}
 \|P(B)-K_0\|\le\tfrac32\|B\| .
\end{equation}
\end{lemma}
\begin{proof}
Set $R=W^*P(B)W$. The contribution of the strictly lower triangular part of $B$ to $R_{jk}$ is
\[
 \frac1{N^2}\sum_p b_p
 \sum_{r=0}^{N-1}(q_p/q_j)^r\sum_{s=0}^{r-1}(q_k/q_p)^s .
\]
The half-diagonal term contributes a real scalar matrix.
Suppose $j\ne k$.
For $p\ne k$, summing the inner geometric series and then summing over $r$ leaves only the term $p=j$.
For $p=k$, use $\sum_{r=0}^{N-1}rz^r=-N/(1-z)$ when $z^N=1$ and $z\ne1$.
Together these terms give
\[
 R_{jk}=\frac{b_j-b_k}{N(1-q_k/q_j)}\quad(j\ne k).
\]
On the diagonal, $R+R^*=b$ determines the real part.
The summand with $p=j$ is real.
For $p\ne j$, put $z=q_p/q_j$ and group the summands by $t=r-s$.
The coefficient of $b_p$ is
\[
 \frac1{N^2}\sum_{t=1}^{N-1}(N-t)z^t
 =\frac{z}{N(1-z)}
 =-\frac1{2N}+\frac{\ii}{2N}\cot\frac{\pi(p-j)}{N}.
\]
It follows that $R_{jj}=b_j/2+\ii\kappa_j$.
The matrix
\[
 H=W^*\diag\left(\frac{N-1-2r}{2N}\right)_{r=0}^{N-1}W
\]
has zero diagonal and entries $H_{jk}=1/[N(1-q_k/q_j)]$ for $j\ne k$, by the same geometric sum identities.
We therefore have
\[
 W^*(P(B)-K_0)W=b/2+bH-Hb
\]
and $\|H\|\le1/2$, which proves \eqref{eq:commutator}.
For $b\ge0$, replacing $b$ by $b-\|b\|I/2$ in the commutator leaves it unchanged and improves the bound to $\|b\|$.
Skew-adjointness of $K_0$ and commutation with $B$ follow directly from \eqref{eq:kappa}.
\end{proof}

We now choose the diagonal entries of $b$ so that the phases stay close to a prescribed interval $[0,\alpha]$ and one of them approaches its right endpoint.

\begin{lemma}[Control of the phases]\label{lem:arc}
Let $N=4m$, $m\ge1$, and $0<\eps<1$. Suppose
\begin{align}
 &\eps=b_1\ge\cdots\ge b_m>0,\qquad b_p\log(p+1)\le\eps\quad(1\le p\le m), \label{eq:slow}\\
 &0\le b_p\le\eps/N\quad (p=0\text{ or }m<p<N).\label{eq:tail}
\end{align}
Set $\alpha=(2\pi)^{-1}\sum_{p=1}^m b_p/p$. Then the phases in \eqref{eq:kappa} satisfy
\begin{equation}\label{eq:phasebound}
 |\kappa_0-\alpha|\le\eps,\qquad
 -\eps\le\kappa_j\le\alpha+\eps\quad(0\le j<N).
\end{equation}
\end{lemma}
\begin{proof}
The $3m$ entries in \eqref{eq:tail} contribute at most $3\eps/(8\pi)$ in absolute value to each $\kappa_j$, since $|\cot(\pi k/N)|\le N/\pi$ for integers $k\not\equiv0\pmod N$.
We estimate the contribution from $1\le p\le m$ separately.
For $0<x\le\pi/4$,
\[
 0\le\frac1x-\cot x
 =\frac{\int_0^x t\sin t\,dt}{x\sin x}\le\frac{\pi x}{6}.
\]
At $j=0$, apply this inequality with $x=\pi p/N$ for $1\le p\le m$.
The error in replacing the contribution of these entries by $\alpha$ is at most
\[
 \frac{\pi^2 m(m+1)}{24 N^2}\eps\le\frac{\pi^2}{192}\eps .
\]
Adding the contribution from \eqref{eq:tail} gives $|\kappa_0-\alpha|\le\eps$.

For the upper bound, a term with $1\le p\le m$ can be positive only if $p>j$ or $j-p>N/2$.
Since $m=N/4$, these two cases cannot occur for the same $j$.
In the first case, $\cot x\le1/x$ for $0<x<\pi/2$ and the monotonicity of $b_1,\ldots,b_m$ bound the positive contribution by
\[
 \frac1{2\pi}\sum_{k=1}^{m-j}\frac{b_{j+k}}k\le\alpha.
\]
In the second case, use periodicity to replace $p-j$ by $N-j+p$ in the cotangent.
Since $N-j+p\ge p$, the same bound $\alpha$ follows.

For the lower bound, negative terms with $1\le p\le m$ can occur only when $0<j-p<N/2$.
Their total magnitude is at most
\[
 \frac1{2\pi}\sum_{\substack{1\le p\le m\\ p<j}}\frac{b_p}{j-p}.
\]
Before division by $2\pi$, the terms with $p\le j/2$ sum to at most $\eps$.
For $p>j/2$, the logarithmic bound in \eqref{eq:slow} gives
\[
 \frac{\eps}{\log(1+j/2)}\sum_{k=1}^j\frac1k
 \le\frac{1+\log j}{\log(1+j/2)}\eps\le3\eps\qquad(j\ge1).
\]
The last inequality follows by comparing derivatives for $j\ge1$ and checking the value at $j=1$.
Restoring the contribution of \eqref{eq:tail}, we obtain
\[
 -\left(\frac{4}{2\pi}+\frac{3}{8\pi}\right)\eps
 \le\kappa_j\le\alpha+\frac{3}{8\pi}\eps,
\]
which proves \eqref{eq:phasebound}.
\end{proof}

\begin{remark}
The estimate for $\kappa_0$ places an eigenvalue of $\exp(K_0)$ near $e^{\ii\alpha}$.
The two-sided bounds keep all phases in $[-\eps,\alpha+\eps]$.
Only the lower bound requires the logarithmic condition in \eqref{eq:slow}.
\end{remark}

\section{Selecting the eigenvalues and separating the zeros}\label{sec:selection}

Our goal is to construct $T$ and $c$ in Lemma~\ref{lem:model} so that $I-T^*T-cc^*$ has a prescribed sequence of eigenvalues.
We first show how to impose the logarithmic bound in \eqref{eq:slow} while retaining the divergence needed to reach any prescribed angle.
All logarithms are natural.

\begin{lemma}\label{lem:greedy}
Let $\gamma_1\ge\gamma_2\ge\cdots>0$ tend to zero, and suppose $\sum_j\gamma_j/j=\infty$.
There exists a subsequence $(b_p)$ with $b_1=\eps=\gamma_1$ such that
\[
 b_p\log(p+1)\le\eps\quad(p\ge1),\qquad
 \sum_{p\ge1}b_p/p=\infty .
\]
\end{lemma}
\begin{proof}
Set $b_1=\gamma_1$ and note that $\log 2<1$.
For $p\ge2$, choose $b_p$ to be the first term after $b_{p-1}$ that is at most $\eps/\log(p+1)$.
Such a term exists since $\gamma_j\to0$.
If only finitely many terms are skipped, then $b_p=\gamma_{p+l}$ eventually for some fixed $l\ge0$, and divergence follows by comparison.

Otherwise, for arbitrarily large $p$ we skip at least one term when choosing $b_p$.
By monotonicity, $b_{p-1}>\eps/\log(p+1)$ for each such $p$.
For every fixed $l\ge1$ and each such $p>l$,
\[
 \sum_{j=l}^{p-1}\frac{b_j}{j}\ \ge\
 \frac{\eps}{\log(p+1)}\sum_{j=l}^{p-1}\frac1j .
\]
For each $l$, this bound tends to $\eps$, contradicting the Cauchy criterion.
\end{proof}

The next lemma separates the moduli of the zeros and supplies a functional that is nonzero on every eigenline, as required in Lemma~\ref{lem:model}.
We achieve both by varying the eigenbasis of a positive matrix while keeping its eigenvalues fixed.

\begin{lemma}\label{lem:generic}
Let $b=\diag(b_j)_{j=0}^{N-1}$, where $N\ge2$ and $0<b_j<1$.
Suppose $b_h$ is a simple eigenvalue of $b$ and $v\in\C^N$ satisfies $v_h\ne0$.
For $U\in\mathcal U(N)$, write
\[
 L(U)=\chol(I-UbU^*),\qquad \ell_j(U)=L(U)_{jj}.
\]
For every finite set $E\subset\R$, the unitaries $U$ satisfying the following two conditions form an open dense subset of $\mathcal U(N)$.
\begin{enumerate}
\item[\textup{(i)}] The numbers $\ell_j(U)$ are pairwise distinct and lie outside $E$.
\item[\textup{(ii)}] The vector $Uv$ is cyclic for $L(U)$.
\end{enumerate}
\end{lemma}
\begin{proof}
The functions $\ell_j-\ell_k$ for $j\ne k$ and $\ell_j-a$ for $a\in E$ are real analytic.
For a permutation matrix $U$, the diagonal entries of $L(U)$ are a permutation of the numbers $\sqrt{1-b_k}$.
Thus each $\ell_j$ takes at least two values, and sending the $h$th coordinate to the $j$th gives $\ell_j\ne\ell_k$ for every $k\ne j$.
None of these functions vanishes identically.
For each $j$, consider also the real analytic function
\[
 h_j(U)=e_j^*\prod_{k\ne j}\big(L(U)-\ell_k(U)I\big)\,Uv .
\]
For a permutation sending the $h$th coordinate to the $j$th, the matrix $L(U)$ is diagonal and
\[
 h_j(U)=v_h\prod_{k\ne j}\big(\ell_j(U)-\ell_k(U)\big)\ne0 .
\]
This argument permits arbitrary repetitions among the other entries of $b$.

Each of these functions is nonzero on an open dense set.
Indeed, join any unitary to a permutation at which the function is nonzero by a real analytic path $U\exp(\ii tH)$ with $H=H^*$ and apply the one-variable identity principle.

On the intersection of these finitely many open dense sets, each vector $\prod_{k\ne j}(L(U)-\ell_k(U)I)Uv$ is nonzero and, by the Cayley--Hamilton theorem, is an eigenvector for $\ell_j(U)$.
These vectors lie in the cyclic subspace of $Uv$ and span $\C^N$.
This proves density. Openness follows from continuity of the $\ell_j$ and of the determinant with columns $L(U)^kUv$, $0\le k<N$.
\end{proof}

We now combine the two selection lemmas with the phase estimates of Section~\ref{sec:fourier}.

\begin{proposition}\label{prop:blocks}
Let $D_0=\diag(d_j)$ on $\ell^2$, where $1>d_1\ge d_2\ge\cdots>0$, $d_j\to0$, and $\sum_j d_j/j=\infty$.
Suppose $F\subseteq K\subseteq\T$ are nonempty closed sets and every component of $K$ meets $F$.
Then there exist a direct sum $T$ and a vector $c$ satisfying the hypotheses of Lemma~\ref{lem:model} such that
\begin{equation}\label{eq:target}
 I-T^*T-cc^*\ueq D_0,\qquad
 \sigma(T)=A\cup K,\qquad \overline A\cap\T=F .
\end{equation}
The eigenvalues $a\in A$ have pairwise distinct moduli and satisfy $a/|a|\in F$.
\end{proposition}

\begin{proof}
\emph{Choice of arcs.}
Choose $\eta_n\in F$ and $\theta_n\in[-2\pi,2\pi]$ so that
\begin{equation}\label{eq:arcs}
 \Gamma_n=\{\eta_n e^{\ii t\theta_n}:0\le t\le1\}\subseteq K,\qquad
 y_n=\eta_n e^{\ii\theta_n},
\end{equation}
with every tail of $(\eta_n)$ dense in $F$ and every tail of $(y_n)$ dense in $K$.
For each $l\ge1$, take finite $1/l$-nets in $F$ and $K$.
For each point of the $K$-net, choose an arc in its component from a point of $F$ to that point.
This is possible since every proper closed connected subset of $\T$ is an arc or a singleton.
Add constant arcs at the points of the $F$-net and list the families in order of increasing $l$.

\emph{Preparing the rank-one correction.}
To compensate for the subtraction of $cc^*$ in \eqref{eq:realization}, we first add a rank-one operator to $D_0$.
Choose $u\in\ell^2$ with every coordinate nonzero and $\|u\|^2<1-d_1$, and set
\[
 G=D_0+uu^* .
\]
Then $G$ is compact, positive, and injective, with $\|G\|<1$.
Its eigenvalues $\beta_j$ in nonincreasing order satisfy $\beta_j\ge d_j$ by the min--max principle, so $\sum_j\beta_j/j=\infty$.
Fix an orthonormal eigenbasis of $G$ in this order, including an order within each eigenspace.

In this basis $u$ has infinitely many nonzero coordinates.
Otherwise $u$ would lie in a finite-dimensional $G$-invariant subspace, necessarily invariant under $D_0=G-uu^*$ as well.
Thus $p(D_0)u=0$ for some nonzero polynomial $p$, which is impossible since every original coordinate of $u$ is nonzero and the $d_j$ take infinitely many values.

Moreover, if $Gx=\beta x$ and $u^*x\ne0$, then $\beta$ is simple.
Indeed, in the original coordinates,
\[
 (\beta-d_j)x_j=u_j(u^*x).
\]
Thus $\beta$ differs from every $d_j$.
Since $\beta>0$, the operator $\beta I-D_0$ is invertible, and the eigenspace lies in the span of $(\beta I-D_0)^{-1}u$.
Hence infinitely many simple eigenvalues of $G$ correspond to nonzero coordinates of $u$, even if the multiplicities of the $d_j$ are unbounded.

\emph{Partition into finite blocks.}
At stage $n$, list the unused eigenvalues of $G$ in the fixed order as $(\gamma_j)$.
Only finitely many terms have been removed, and reindexing increases the weights of the retained terms, so $\sum_j\gamma_j/j=\infty$.
Set $\eps_n=\gamma_1$ and apply Lemma~\ref{lem:greedy} to obtain a subsequence $(b_p)$ starting with $\eps_n$.
Let $\tau_n=|\theta_n|$ and choose the least $m\ge1$ such that $\sum_{p=1}^m b_p/p\ge2\pi\tau_n$.
The excess is at most $b_m/m\le\eps_n$, including the case $\tau_n=0$, when $m=1$.
Thus
\begin{equation}\label{eq:threshold}
 2\pi\tau_n\le\sum_{p=1}^m b_p/p\le 2\pi\tau_n+\eps_n .
\end{equation}
Place the selected eigenvectors in positions $1,\ldots,m$ of a block of size $N=4m$, leaving skipped vectors available.
Fill positions $0,m+1,\ldots,N-1$ with unused eigenvectors whose eigenvalues are at most $\eps_n/N$.
Include one with a nonzero coordinate of $u$.
Infinitely many such vectors remain below this cutoff, all with simple eigenvalues.

Write $b^{(n)}$ for the resulting diagonal matrix and $v_n$ for the coordinates of $u$ in this block.
Each stage uses the first remaining vector in the fixed eigenbasis of $G$.
By the end of stage $n$, the first $n$ vectors in that basis have all been used.
Thus the blocks exhaust the basis and $\eps_n\le\beta_n\to0$.

For the Macaev norm, split $b^{(n)}$ into two diagonal matrices supported on positions $1,\ldots,m$ and on the remaining positions, respectively.
The first has Macaev norm $\sum_{p=1}^m b_p/p$.
The second has trace at most $3m\eps_n/N$.
Applying the triangle inequality before rearranging the entries avoids any assumption on how the two lists interlace.
Since $\tau_n\le2\pi$, \eqref{eq:threshold} gives
\begin{equation}\label{eq:weightedbound}
 \|b^{(n)}\|=\eps_n,\qquad
 \|b^{(n)}\|_\omega\le4\pi^2+2 .
\end{equation}

\emph{Locating the comparison unitaries.}
For the current block, take the Fourier matrix $W$ of Lemma~\ref{lem:fourier} and set $B=Wb^{(n)}W^*$.
By \eqref{eq:weightedbound}, we may apply Lemma~\ref{lem:chol} with $r=\|G\|$ and $M_0=4\pi^2+2$.
Taking adjoints replaces $\exp(-K_0)$ by $\exp(K_0)$, so Lemma~\ref{lem:fourier} gives
\[
 \|\chol(I-B)^*-\exp(K_0)\|\le C\eps_n ,
\]
where $C$ depends only on $\|G\|$.
The entries of $b^{(n)}$ satisfy \eqref{eq:slow} and \eqref{eq:tail} with $\eps=\eps_n$.
Moreover, \eqref{eq:threshold} gives $0\le\alpha-\tau_n\le\eps_n/(2\pi)$.
Lemma~\ref{lem:arc} therefore yields
\[
 |\kappa_0-\tau_n|\le2\eps_n,\qquad
 -\eps_n\le\kappa_j\le\tau_n+2\eps_n.
\]
To orient the arc $\Gamma_n$, define
\[
 (W_n,Y_n)=
 \begin{cases}
  (W,\eta_n\exp K_0),&\theta_n\ge0,\\
  (\overline W,\eta_n\overline{\exp K_0}),&\theta_n<0 .
 \end{cases}
\]
For $\theta_n<0$, entrywise complex conjugation reverses the phases before the rotation by $\eta_n$.
Uniqueness of the Cholesky factor gives $\chol(I-\overline B)=\overline{\chol(I-B)}$.
Since $|e^{\ii x}-e^{\ii y}|\le|x-y|$, the estimates above imply
\begin{align}
 \|\eta_n\chol(I-W_nb^{(n)}W_n^*)^*-Y_n\|&\le C\eps_n,\label{eq:near}\\
 \max_{\lambda\in\sigma(Y_n)}\dist(\lambda,\Gamma_n)
       +\dist(y_n,\sigma(Y_n))&\le 4\eps_n .\label{eq:control}
\end{align}

\emph{Separating the zeros and choosing the coupling.}
Apply Lemma~\ref{lem:generic} to $b^{(n)}$ and $v_n$, taking $E$ to be the set of moduli used in earlier blocks.
Choose $U_n$ in the open dense set of that lemma sufficiently close to $W_n$ that the corresponding Cholesky factors differ by less than $\eps_n$ in norm.
This step requires only continuity in the current finite dimension.
We keep $Y_n$ fixed and put
\[
 B_n=U_nb^{(n)}U_n^*,\qquad L_n=\chol(I-B_n),\qquad
 T_n=\eta_n L_n^*,\qquad c_n=U_nv_n .
\]
Then $I-T_n^*T_n=B_n>0$.
The eigenvalues of $T_n$ are $\eta_n(L_n)_{jj}$, and their moduli are distinct both within the block and across blocks.
Moreover,
\[
 \sqrt{1-\eps_n}\le (L_n)_{jj}<1
\]
because the diagonal entries of $L_n^{-1}$ are the reciprocals of those of $L_n$, $\|L_n^{-1}\|=(1-\eps_n)^{-1/2}$, and $\|L_n\|<1$.
In particular, each $T_n$ is an invertible strict contraction.
The moduli of its eigenvalues tend to $1$ uniformly in the block as $n\to\infty$.
Since $F$ is closed and every tail of $(\eta_n)$ is dense in $F$, the set $A=\bigcup_n\sigma(T_n)$ satisfies $F_A=F$.

To verify the eigenvector condition in \eqref{eq:c}, suppose $T_nx=\lambda x$ and $x^*c_n=0$. Then
\[
 x^*L_n^k c_n=(\eta_n\bar\lambda)^k x^*c_n=0\qquad(k\ge0).
\]
Cyclicity of $c_n$ for $L_n$ forces $x=0$. Only cyclicity within the block is needed.

\emph{Passage to the direct sum.}
Let $V$ be the unitary that takes coordinates in the fixed eigenbasis of $G$, groups them into the chosen blocks, and applies $U_n$ in block $n$.
Set $c=Vu=\bigoplus_n c_n$ and $T=\bigoplus_nT_n$.
Since $VGV^*=\bigoplus_n B_n$ and $cc^*=Vuu^*V^*$, we have
\[
 I-T^*T=VGV^*,\qquad I-T^*T-cc^*=VD_0V^* .
\]
The cancellation in the second identity uses the single rank-one operator $cc^*$ on the whole direct sum, including all its off-diagonal blocks $c_nc_m^*$.
This identity gives $cc^*\le I-T^*T$, completing the verification of \eqref{eq:c}.

The estimate in Lemma~\ref{lem:model} gives $\sigma(T)\cap\D=A$.
For the boundary spectrum we compare the direct sums modulo compact operators, avoiding any assumption on the spectral variation of the nonnormal blocks $T_n$.
Set $Y=\bigoplus_nY_n$.
By \eqref{eq:near} and the choice of $U_n$,
\[
 \|T_n-Y_n\|\le(C+1)\eps_n\longrightarrow0 .
\]
The blocks are finite dimensional, so $T-Y$ is compact. Diagonalizing $Y$ gives
\begin{equation}\label{eq:tailsp}
 \se(T)=\se(Y)=\bigcap_{l\ge1}\overline{\bigcup_{n\ge l}\sigma(Y_n)} .
\end{equation}
Indeed, each point in the intersection admits an orthonormal sequence of approximate eigenvectors for $Y$ in distinct blocks, precluding Fredholmness.
Outside the intersection the distance to the block spectra on some tail is positive.
Normality gives uniformly bounded inverses on that tail, and the remaining sum is finite dimensional.

The right-hand side of \eqref{eq:tailsp} lies in $K$ by \eqref{eq:control} and $\Gamma_n\subseteq K$.
Conversely, for each $\lambda\in K$, choose a subsequence along which $y_n\to\lambda$.
The second term in \eqref{eq:control} gives eigenvalues of the corresponding $Y_n$ tending to $\lambda$.
Thus $\se(T)=K$.

For $\lambda\in\T\setminus K$, the Fredholm operator $T-\lambda I$ has index zero by local constancy and invertibility outside the closed disc.
Each block is a strict contraction, so $T-\lambda I$ is injective and therefore invertible.
This proves \eqref{eq:target}.
\end{proof}

\begin{remark}
The failure of the Blaschke condition can also be seen directly in the construction.
If $N_n$ is the size of $T_n$, then
\[
 \sum_{a\in\sigma(T_n)}(1-|a|^2)
 \ \ge\ N_n-\tr(T_n^*T_n)=\tr B_n .
\]
Indeed, the sum of the squared moduli of the diagonal entries is at most the squared Hilbert--Schmidt norm of $T_n$.
Since $\sum_n\tr B_n=\sum_j\beta_j=\infty$ and $1-|a|^2\le2(1-|a|)$, the zeros in Proposition~\ref{prop:blocks} fail the Blaschke condition, in agreement with Remark~\ref{rem:blaschke}.
\end{remark}

\section{Completion of the proofs}\label{sec:assembly}

\begin{proof}[Proof of Theorem~\ref{thm:main}]
Proposition~\ref{prop:necessary} gives \eqref{eq:spec} and the component condition.
The sufficiency assertion of Theorem~\ref{thm:ideal}, proved in Section~\ref{sec:necessary}, gives $K=F$ when $D\in\M$.
This proves necessity.
For the converse, Proposition~\ref{prop:small} handles the case $D\in\M$.

Suppose $D\notin\M$, and list the positive eigenvalues of $D$ other than $1$ as $t_1\ge t_2\ge\cdots>0$, counted with multiplicity.
The weighted shift in Lemma~\ref{lem:model} requires an infinite sequence $\rho$ even when $\ker D$ is finite dimensional.
We therefore reserve an infinite summable subsequence $r_k=t_{i_k}\le2^{-k}$ for that shift.
The remaining eigenvalues, listed in nonincreasing order, satisfy
\[
 1>d_1\ge d_2\ge\cdots>0,\qquad \sum_{j\ge1}d_j/j=\infty .
\]
Indeed, $\sum_jt_j/j=\infty$, the removed terms have finite weighted sum, and reindexing can only increase the weights of the retained terms.

Form $\rho$ by listing the $r_k$ together with $\dim\ker D$ zeros, interlacing the two sequences when the kernel is infinite dimensional.
Then $\rho_j\to0$ and
\[
 D\ueq 1\oplus D_0\oplus\diag(\rho_j),\qquad D_0=\diag(d_j).
\]
Apply Proposition~\ref{prop:blocks} to $D_0,F,K$.
It gives $T$ and $c$ satisfying \eqref{eq:c} with $B-cc^*\ueq D_0$, where $B=I-T^*T$.
Lemma~\ref{lem:model} now yields $D_M\ueq D$ and $S_A\ueq T$.
The assertions about the zeros and the spectrum follow from Proposition~\ref{prop:blocks}.
\end{proof}

\begin{proof}[Completion of the proof of Theorem~\ref{thm:ideal}]
Section~\ref{sec:necessary} proves \textup{(ii)}$\Rightarrow$\textup{(i)} without contractivity.
Conversely, suppose $\J\not\subseteq\M$ and take $X\in\J\setminus\M$.
Then $X$ has infinite rank. Define
\[
 d_j=\frac{s_j(X)}{2\|X\|}\qquad(j\ge1).
\]
Let $V$ and $U$ be the isometries taking the standard basis of $\ell^2$ to the right and left singular vectors of $X$, respectively.
Then $\diag(d_j)=U^*XV/(2\|X\|)\in\J$.

Let $S$ be the unilateral shift, $Se_j=e_{j+1}$. Then
\[
 1\oplus\diag(d_j)=e_1e_1^*+S\diag(d_j)S^*\in\J,
\]
since every nonzero two-sided ideal contains the finite-rank operators.
This argument requires no closure assumption on $\J$.

Corollary~\ref{cor:real} with $q=0$ now gives a contractive coordinate multiplier with $D_M\in\J$ and a zero set $A$ for which $\sigma(S_A)\ne\overline A$.
Thus \textup{(i)} fails in both formulations.
\end{proof}

\begin{example}
Let $d_j=1/\log(j+2)$ for $j\ge1$ and fix $D=1\oplus\diag(d_j)$.
Then $\sum_j d_j/j=\infty$.
With $D_M\ueq D$ and $F=\{-1,1\}$, Theorem~\ref{thm:main} allows us to realize
\[
 K=\{e^{\ii t}:|t|\le\pi/4\}\ \cup\
   \{-e^{\ii t}:|t|\le\pi/4\}
\]
using only real zeros.
With the same defect and the same $F$, we can also realize the entire circle.
However, adjoining the single point $\ii$ to the displayed set produces a component disjoint from $F$ and is therefore impossible.
\end{example}

\section{An application to complete Pick spaces}\label{sec:pick}

The absence of a contractivity assumption in Theorem~\ref{thm:ideal} is particularly useful for complete Pick spaces.
Let $\Hil$ be a regular unitarily invariant complete Pick space on $\D$ with kernel
\[
 k(z,w)=\sum_{n\ge0}a_n(z\bar w)^n,\qquad
 a_0=1,\quad a_n>0,\quad a_n/a_{n+1}\longrightarrow1 .
\]
In the orthonormal basis $(\sqrt{a_n}z^n)_{n\ge0}$, the coordinate multiplier $M$ is a weighted shift with weights $\sqrt{a_n/a_{n+1}}$.
These weights tend to $1$, so the Fredholm argument of Section~\ref{sec:model} gives the division property.
The defect is
\begin{equation}\label{eq:pickdef}
 D_M\ueq 1\oplus\diag(1-a_n/a_{n+1})_{n\ge0}.
\end{equation}
Within this class, only the Hardy space has a contractive coordinate multiplier.
Indeed, the coefficients $b_j$ in $1-1/k(z,w)=\sum_{j\ge1}b_j(z\bar w)^j$ are nonnegative and satisfy $\sum_j b_j\le1$ and $b_1=a_1$ \cite[Section~2.2]{CT}.
Contractivity gives $a_1\ge1$.
Hence $b_1=1$ and all other $b_j$ vanish, so $k(z,w)=(1-z\bar w)^{-1}$.

Write $\mathcal M=\operatorname{Mult}(\Hil)$ and $\mathfrak a_A=I_A\cap\mathcal M$.
We follow the terminology of Clou\^atre and Timko \cite{CT}, with theorem numbers referring to the arXiv version.
For a weak-$*$ closed ideal $\mathfrak a\subseteq\mathcal M$, its support is
\[
 \operatorname{supp}(\mathfrak a)
 =\{\lambda\in\C:1\notin\mathfrak a+(z-\lambda)\mathcal M\}.
\]
A point $\xi$ belongs to the set $\operatorname{Loc}(\mathfrak a)$ of localizable points if for every $r>0$ there exist weak-$*$ closed ideals $\mathfrak b,\mathfrak c$ such that
\[
 \mathfrak c\not\subseteq\mathfrak a,\qquad
 \mathfrak b\mathfrak c\subseteq\mathfrak a,\qquad
 \operatorname{supp}(\mathfrak b)\cap\operatorname{supp}(\mathfrak a)
 \subseteq B(\xi,r).
\]

\begin{corollary}\label{cor:pick}
For every zero set $A$ of $\Hil$,
\[
 \operatorname{Loc}(\mathfrak a_A)=\overline A
 \ \subseteq\ \operatorname{supp}(\mathfrak a_A)=\sigma(S_A).
\]
If $D_M\in\M$, all four sets coincide.
In this case, for every $\lambda\notin\overline A$ there is a multiplier $g_\lambda$ such that $1-(z-\lambda)g_\lambda\in\mathfrak a_A$.
\end{corollary}

\begin{proof}
Since $1\in\Hil$, we may identify each multiplier with the function it defines in $\Hil$.
By multiplier invariance of $I_A$, a multiplier $\varphi$ belongs to $\mathfrak a_A$ precisely when $\varphi\Hil\subseteq I_A$.
By \cite[Theorem~2.2]{CT}, the ideal $\mathfrak a_A$ is weak-$*$ closed and $[\mathfrak a_A\Hil]=I_A$, where brackets denote closed linear span.
Thus \cite[Theorem~3.8]{CT} identifies $\operatorname{supp}(\mathfrak a_A)$ with $\sigma(S_A)$, which contains $\overline A$.

To prove localizability, fix $\xi\in\overline A$ and $r>0$, and choose $a\in A\cap B(\xi,r)$.
Lower the multiplicity of $a$ by one, deleting $a$ if $m_a=1$.
The resulting zero set $A'$ is the full zero set of $f_0/(z-a)$.
Take
\[
 \mathfrak c=\mathfrak a_{A'},\qquad
 \mathfrak b=\{\varphi\in\mathcal M:\varphi(a)=0\}.
\]
Since $I_{A'}$ strictly contains $I_A$, the closed-span identity gives $\mathfrak c\not\subseteq\mathfrak a_A$.
The orders of vanishing give $\mathfrak b\mathfrak c\subseteq\mathfrak a_A$.
Evaluation at $a$ and the inclusion $z-a\in\mathfrak b$ show that $\operatorname{supp}(\mathfrak b)=\{a\}$.
Thus $\xi\in\operatorname{Loc}(\mathfrak a_A)$.

Conversely, fix $\xi\in\operatorname{Loc}(\mathfrak a_A)$ and $r>0$, and choose $\mathfrak b,\mathfrak c$ as in the definition.
Take $\psi\in\mathfrak c\setminus\mathfrak a_A$.
At some $a\in A$, the order of vanishing of $\psi$ is less than $m_a$.
Since $\mathfrak b\psi\subseteq\mathfrak a_A$, every element of $\mathfrak b$ vanishes at $a$.
Hence $a$ belongs to both supports and $|a-\xi|<r$.
Letting $r$ tend to zero gives $\xi\in\overline A$.
The remaining assertions follow from Theorem~\ref{thm:ideal} and the definition of support.
\end{proof}

\begin{example}[The Dirichlet space]
Equip the Dirichlet space with the complete Pick norm $\|f\|^2=\sum_{n\ge0}(n+1)|\widehat f(n)|^2$ \cite[Example~2.4]{CT}.
Then $a_n=1/(n+1)$, so \eqref{eq:pickdef} gives
\[
 \|M\|=\sqrt2,\qquad D_M\ueq\diag(1,-1,-1/2,-1/3,\ldots).
\]
Thus $D_M$ is Hilbert--Schmidt and Corollary~\ref{cor:pick} applies.
For the usual equivalent norm with square $|f(0)|^2+\int_{\D}|f'|^2\,dA$, where $dA$ is normalized area measure, the shift weights are $1,\sqrt2,\sqrt{3/2},\ldots$.
The identity map induces a bounded invertible map intertwining the two quotient shifts.
Consequently, the spectral formula $\sigma(S_A)=\overline A$ holds for either norm.
\end{example}

\subsection*{Acknowledgments}
This work was partially supported by the National Natural Science
Foundation of China (Grant No.~12271090) and the Jiangsu Provincial
Scientific Research Center of Applied Mathematics (Grant No.~BK20233002).

\subsection*{AI Use Disclosure}
The authors used GPT 6.3 Astra to assist in developing the mathematical
construction and proofs, as well as in checking the main results.
AI tools were also used to improve the clarity and style of the exposition.
The authors take full responsibility for the content of the final
manuscript, including all mathematical arguments and conclusions.


\begin{thebibliography}{STZ}

\bibitem[CT]{CT}
R. Clou\^atre and E. J. Timko,
\href{https://doi.org/10.1016/j.aim.2023.109085}{\emph{Localizable points in the support of a multiplier ideal and spectra of constrained operators}},
Adv. Math. \textbf{425} (2023), Paper No.~109085.
\href{https://arxiv.org/abs/1911.03525}{arXiv:1911.03525}.

\bibitem[DH]{DH}
K. R. Davidson and H. Huang,
\href{https://doi.org/10.1512/iumj.1994.43.43006}{\emph{Universal factorization of positive operators}},
Indiana Univ. Math. J. \textbf{43} (1994), 131--142.

\bibitem[Gam]{Gam}
M. F. Gamal\textquoteright{},
\href{https://www.mathnet.ru/eng/znsl3479}{\emph{On contractions with compact defects}},
Zap. Nauchn. Sem. POMI \textbf{366} (2009), 13--41.
English translation in \href{https://doi.org/10.1007/s10958-010-9811-6}{J. Math. Sci. (N.Y.) \textbf{165} (2010), 435--448}.

\bibitem[GK]{GK}
I. C. Gohberg and M. G. Kre\u{\i}n,
\emph{Theory and Applications of Volterra Operators in Hilbert Space},
Transl. Math. Monogr., vol.~24, Amer. Math. Soc., Providence, RI, 1970.

\bibitem[HZ]{HZ}
W. He and G. Zhu,
\href{https://doi.org/10.1016/j.aim.2026.111293}{\emph{Spectrum of compression of the coordinate multiplier}},
Adv. Math. \textbf{504} (2026), Paper No.~111293.

\bibitem[Hed]{Hed}
H. Hedenmalm,
\href{https://doi.org/10.1006/jfan.1993.1118}{\emph{Spectral properties of invariant subspaces in the Bergman space}},
J. Funct. Anal. \textbf{116} (1993), 441--448.

\bibitem[Her]{Her}
D. A. Herrero,
\href{https://jot.theta.ro/jot/archive/1988-020-002/1988-020-002-004.pdf}{\emph{Most quasitriangular operators are triangular, most biquasitriangular operators are bitriangular}},
J. Operator Theory \textbf{20} (1988), 251--267.

\bibitem[Kal]{Kal}
N. J. Kalton,
\href{https://kaltonmemorial.missouri.edu/assets/docs/collect2007.pdf}{\emph{Perturbations of the $H^\infty$-calculus}},
Collect. Math. \textbf{58} (2007), 291--325.

\bibitem[Ker]{Ker}
L. K\'erchy,
\href{https://doi.org/10.1016/0022-1236(86)90035-2}{\emph{On the spectra of contractions belonging to special classes}},
J. Funct. Anal. \textbf{67} (1986), 153--166.

\bibitem[Kre]{Kre}
M. G. Kre\u{\i}n,
\href{https://www.mathunion.org/fileadmin/ICM/Proceedings/ICM1966.1/ICM1966.1.ocr.pdf\#page=193}{\emph{Analytical problems and results of the theory of linear operators in Hilbert space}} (Russian),
Proc. Internat. Congress Math. (Moscow, 1966), vol.~1, Mir, Moscow, 1968, 189--216.

\bibitem[Mac]{Mac}
V. I. Macaev,
\href{https://www.mathnet.ru/eng/dan25286}{\emph{A class of completely continuous operators}} (Russian),
Dokl. Akad. Nauk SSSR \textbf{139} (1961), 548--551.

\bibitem[Moe]{Moe}
J. W. Moeller,
\emph{On the spectra of some translation invariant spaces},
J. Math. Anal. Appl. \textbf{4} (1962), 276--296.

\bibitem[Mur]{Mur}
I. Murray,
\href{https://arxiv.org/abs/1602.07527}{\emph{Differentiation of the Cholesky decomposition}},
arXiv:1602.07527 (2016).

\bibitem[Pok]{Pok}
A. Pokrzywa,
\href{https://jot.theta.ro/jot/archive/1980-003-002/1980-003-002-001.pdf}{\emph{Spectra of compressions of an operator with compact imaginary part}},
J. Operator Theory \textbf{3} (1980), 151--158.

\bibitem[RR]{RR}
M. Radjabalipour and H. Radjavi,
\href{https://doi.org/10.4153/CJM-1975-080-8}{\emph{On decomposability of compact perturbations of normal operators}},
Canad. J. Math. \textbf{27} (1975), 725--735.

\bibitem[STZ]{STZ}
F. Sukochev, K. Tulenov and D. Zanin,
\href{https://doi.org/10.1016/j.jfa.2019.05.012}{\emph{The optimal range of the Calder\`on operator and its applications}},
J. Funct. Anal. \textbf{277} (2019), 3513--3559.

\bibitem[Zho]{Zho}
W. Zhou,
\href{https://doi.org/10.1002/nla.2045}{\emph{Triangular truncation and its extremal matrices}},
Numer. Linear Algebra Appl. \textbf{23} (2016), 642--655.

\bibitem[Zhu]{Zhu}
K. Zhu,
\href{https://doi.org/10.1215/ijm/1255984691}{\emph{Operators in Cowen--Douglas classes}},
Illinois J. Math. \textbf{44} (2000), 767--783.

\end{thebibliography}
\end{document}